\documentclass[preprint,12pt]{elsarticle}
\usepackage{amsmath,amssymb,amsthm}
\usepackage{pifont}
\usepackage{tikz}
\usepackage{CJKutf8}
\usepackage[utf8]{inputenc}
\usepackage{cleveref}
\usepackage{mathrsfs}
\usepackage{float}

\DeclareMathOperator{\Orb}{Orb}
\DeclareMathOperator{\Stab}{Stab}
\usetikzlibrary{arrows.meta,positioning}
\theoremstyle{plain}
\newtheorem{theorem}{Theorem}[section]
\newtheorem{proposition}[theorem]{Proposition}
\newtheorem{lemma}[theorem]{Lemma}
\newtheorem{corollary}[theorem]{Corollary}
\theoremstyle{definition}
\newtheorem{definition}[theorem]{Definition}
\newtheorem{example}[theorem]{Example}

\theoremstyle{remark}
\newtheorem{remark}[theorem]{Remark}

\begin{document}

\begin{frontmatter}

\title{\textbf{Cayley graphs of cyclic groups and monogenic semigroups}}

\author[1]{Lu Li}
\ead{lulimath@163.com}

\author[1]{Yong Shao\corref{cor1}}
\ead{yongshaomath@126.com}

\author[1]{Lingli Zeng}
\ead{zengll929@nwu.edu.cn}

\affiliation[1]{organization={School of Mathematics},
            addressline={Northwest University},
            city={Xi'an},
            postcode={710127},
            state={Shaanxi},
            country={China}}

\cortext[cor1]{Corresponding author(s).}

\nonumnote{\textbf{Funding.} Lu Li, Yong Shao, and Lingli Zeng are
supported by Shaanxi provincial Natural Science Basic Research Program
Project (No.~2025JC-YBMS-086).}

\begin{abstract}
We study generalized colour-permuting isomorphisms of Cayley digraphs and their application to finite monogenic semigroups. We give necessary and sufficient conditions for colour-permuting isomorphisms of Cayley graphs over finite cyclic groups and finite groups, and for Cayley graphs over finite monoids when the connection sets generate the monoids. For a finite monogenic semigroup with index $m$ and period $r$, we define a natural surjective homomorphism onto the cyclic group $\mathbb{Z}_r$ and describe the equivalence classes of its kernel relation. Distinct connection elements may induce the same translation on the cyclic part. After identifying such elements as a single effective colour, the resulting colour-reduced digraph is generalized colour-permuting isomorphic to a Cayley digraph over $\mathbb{Z}_r$. Conversely, for a fixed index $m$ and a non-empty connection set $C\subseteq\mathbb{Z}_r$, we characterize the non-empty connection subsets of the monogenic semigroup whose colour-reduced cyclic-part digraph is generalized colour-permuting isomorphic to $\operatorname{Cay}(\mathbb{Z}_r,C)$. We also derive a formula for the number of these connection subsets as a weighted sum over the orbit of $C$ under the unit group of $\mathbb{Z}_r$. 
\end{abstract}


\end{frontmatter}


\section{Introduction}

Cayley graphs of groups play a central role in algebraic graph theory. Biggs \cite{Biggs1993} systematically expounded this correspondence between group structure and Cayley graphs. Subsequently, many researchers began to study Cayley graphs on groups. For example, in references \cite{WitteGallian1984, GhaderpourMorris2014, CurranGallian1996, PakRadoicic2009}, a series of results on the existence of Hamiltonian cycles and Hamiltonian paths in various classes of Cayley graphs has been obtained. 
In particular, the automorphism group of a Cayley graph is a central focus in the study of Cayley graphs. Godsil \cite{Godsil1981} studied the full automorphism group of a graph. Imrich and Watkins \cite{ImrichWatkins1976} examined the automorphism groups of Cayley graphs. Praeger \cite{Praeger1999} analysed the automorphism groups of finite normal edge-transitive Cayley graphs. These studies show that the connection set, the local action of translations, and the full automorphism group are closely interrelated.

As research on Cayley graphs of groups continues to advance, Cayley graphs of semigroups have also attracted considerable attention from many researchers. Kelarev \cite{Kelarev2003} established a graph-algebraic system framework for semigroups. Kelarev and Praeger \cite{KelarevPraeger2003} systematically extended the study of vertex-transitivity of Cayley graphs of groups to semigroups and introduced the colour-preserving automorphism group $\text{ColAut}_S(G)$ to characterize the symmetry of Cayley graphs of semigroups. Luo et al. \cite{LuoHaoClarke2011} characterized the basic structure of Cayley graphs of completely simple semigroups and gave conditions under which such Cayley graphs are disjoint unions of complete graphs or strongly connected bipartite graphs. Hao et al. \cite{HaoGaoLuo2011} studied Cayley graphs of symmetric inverse semigroups with the zero element removed. They proved that such a graph is colour-preserving vertex-transitive if and only if the connection set $A$ is contained in the symmetric group and the group generated by $A$ acts semiregularly on $X$. Khosravi and Mahmoudi \cite{KhosraviMahmoudi2010} studied Cayley graphs of rectangular groups.


Some meaningful results have also been obtained by scholars concerning the isomorphism of Cayley graphs of semigroups. Wang \cite{Wang2017} proved that every vertex-transitive, connected, undirected Cayley graph of a finite semigroup is necessarily isomorphic to a Cayley graph of a group, and further obtained that every vertex-transitive Cayley graph of a finite inverse semigroup is also isomorphic to a Cayley graph of a group. Alimirzaei and Witte Morris \cite{AlimirzaeiWitteMorris2025} studied colour-permuting automorphisms in the special setting of complete Cayley graphs. Khosravi et al. \cite{Khosravi2014} investigated colour automorphism vertex-transitivity of semigroups. Khosravi \cite{Khosravi2017} explicitly determined the colour-permutable automorphism group, and also characterized the corresponding colour-preserving automorphism group and the endomorphism monoid of the Cayley graph.

Finite monogenic semigroups provide a natural setting in which to study the relationship between semigroup structure and Cayley digraphs. If $S=\langle a\rangle$ is finite, then the elements in this periodic part form a cyclic group, while the preceding elements form the non-cyclic part of $S$. This decomposition makes finite monogenic semigroups a useful class for examining how the structure of a semigroup is reflected in its Cayley graphs and how the cyclic part relates to Cayley graphs of cyclic groups. Recent work of Li et al. \cite{LiShaoZeng2026} studies weakly connected components and labelled colour-permuting isomorphisms of Cayley graphs over finite monogenic semigroups. The present paper focuses on the colour-reduced digraph induced on the cyclic part and on the connection subsets that realize a prescribed cyclic type.

In this paper, we study Cayley graphs of monogenic semigroups and their connections with Cayley graphs of cyclic groups by generalized colour-permuting isomorphisms. 
In Section 3, we establish the necessary and sufficient conditions for colour-permuting isomorphisms of Cayley graphs associated with finite cyclic groups, general finite groups, and finite monoids, respectively. 
In Section 4, we show that, after identifying connection elements
that induce the same translation on the cyclic part, the resulting
colour-reduced digraph is generalized colour-permuting isomorphic to
a Cayley digraph over the cyclic group of order $r$.
In Section~5, for a fixed index $m$ and a non-empty connection set $C\subseteq\mathbb{Z}_r$, we classify the non-empty connection subsets of the corresponding monogenic semigroup whose colour-reduced cyclic-part digraphs are generalized colour-permuting isomorphic to $\text{Cay}(\mathbb{Z}_r,C)$. We also derive a formula for the number of these connection subsets in terms of the orbit of $C$ under the unit group of $\mathbb{Z}_r$. Finally, Section 6 presents a concrete example to comprehensively verify and demonstrate the theoretical results established in Sections 4 and 5.

\section{Preliminaries}
A finite monogenic semigroup $S$ is generated by a single element $a$ \cite{Howie1995}, that is, 
\begin{gather*}
     S = \left\langle a \right\rangle=\langle a\mid a^{m+r}=a^m\rangle
    =\{a,a^2,\ldots, a^{m-2}, a^{m-1},a^m,\ldots,a^{m+r-1}\},
\end{gather*}
where $m$ is the \textit{index} and $r$ is the \textit{period}.

We divide $\left\langle a \right\rangle$ into two subsets, 
\begin{align*}
    \{a,a^2,\ldots, a^{m-2}, a^{m-1}\} \text{ and }
    \{a^m,a^{m+1},\ldots,a^{m+r-1}\}.
\end{align*}
We call the elements of $\{a,a^2,\ldots, a^{m-2}, a^{m-1}\}$ non-cyclic elements and this set is called the non-cyclic part of the monogenic semigroup, denoted by $\textbf{\textit{NCP}}$. Similarly, we call the elements of $\{a^m,a^{m+1},\ldots,a^{m+r-1}\}$ cyclic elements and this set is called the cyclic part of the monogenic semigroup, denoted by $\textbf{\textit{CP}}$.

Throughout this paper, unless otherwise stated, the monogenic semigroup is denoted by $\left\langle a \right\rangle$, with index $m$ and period $r$. 

Let $\mathbb{Z}/r\mathbb{Z}$ be the ring of residues modulo $r$. The \textit{multiplicative unit group} $U(\mathbb{Z}_r)$ \cite{DummitFoote2004} of $\mathbb{Z}/r\mathbb{Z}$ is defined as 
\begin{gather*}
    U(\mathbb{Z}_r) = \{\overline{x} : \gcd(x, r) = 1\}. 
\end{gather*}

For an arbitrary map $f : X \to Y$, the kernel relation $\ker f$ is the subset of $X \times X$ given by 
\begin{gather*}
    \ker f = \{(x_1, x_2) \in X \times X : f(x_1) = f(x_2)\}.
\end{gather*}
The kernel relation is an equivalence relation on $X$. 

A \textit{digraph} $\Gamma$ consists of a \textit{vertex} set $V(\Gamma)$ and an \textit{edge} set $E(\Gamma)$, where an edge is an ordered pair of vertices of $\Gamma$. Equivalently, 
\begin{gather*}
    E(\Gamma) \subseteq V(\Gamma) \times V(\Gamma). 
\end{gather*} 

For a semigroup $S$ and a non-empty subset $C \subseteq S$, the \textit{Cayley graph} $\text{Cay}(S, C)$ \cite{KelarevPraeger2003} is the digraph defined by
\begin{gather*}
    V(\text{Cay}(S, C)) = S \text{ and } E(\text{Cay}(S, C)) = \{(s, cs) : s \in S, c \in C\}. 
\end{gather*}

For a subset $Y \subseteq S$, we denote by $\text{Cay}(S, C)[Y]$ the \textit{induced subgraph} of $\text{Cay}(S, C)$ on $Y$, namely the graph with vertex set $Y$ whose edges are exactly those edges of $\text{Cay}(S, C)$ both of whose endpoints lie in $Y$. In particular, for a finite monogenic semigroup $\left\langle a \right\rangle$ with cyclic part $\textbf{\textit{CP}}$, the notation $\text{Cay}(S, C)[\textbf{\textit{CP}}]$ denotes the induced subgraph on $\textbf{\textit{CP}}$. All graphs discussed in this paper are directed graphs.

In what follows, we discuss the relationship between Cayley graphs over monogenic semigroups and cyclic groups. When the period $r=1$, the corresponding Cayley graph over the cyclic group has only one vertex, which is a trivial case. If $m = 1$, then such a monogenic semigroup is in fact a cyclic group. Therefore, throughout this paper we consider only the case $m \ge 2$ and $r\ge 2$.

Let $G$ be a group acting on a non-empty set $X$ \cite{DummitFoote2004} and denote the action by
\begin{gather*}
    G \times X \to X \text{ and } (g, x) \mapsto g \circ x. 
\end{gather*} 
For any $x \in X$, the \textit{orbit} of $x$ under this action is 
\begin{gather*}
    \Orb_G(x) = \{g \circ x : g \in G\}. 
\end{gather*}
For any $x \in X$, the \textit{stabilizer} of $x$ under this action is
\begin{gather*}
    \Stab_G(x) = \{g \in G : g \circ x = x\}.
\end{gather*}

\section{Colour-permuting isomorphisms of Cayley graphs over finite monoids}

Recall that a graph isomorphism between two graphs $\Gamma_1 = (V_1, E_1)$ and $\Gamma_2 = (V_2, E_2)$ is a bijection $\varphi : V_1 \to V_2$ such that $(u, v) \in E_1$ if and only if $(\varphi(u), \varphi(v)) \in E_2$. When $\Gamma_1 = \Gamma_2$, such a graph isomorphism is a graph automorphism. For Cayley graphs of semigroups, the most immediate strengthening is a colour-preserving automorphism, namely a graph automorphism $\varphi$ that additionally sends every edge to an edge of the same colour. Allowing a bijection between the connection sets, rather than requiring every colour to remain fixed, leads to the following notion of colour-permuting isomorphism. The two connection sets need not be distinct.

\begin{definition}\label{def: colour-permuting isomorphic}
(\cite{LiShaoZeng2026})
Let $S$ be a finite semigroup and let $C_1, C_2 \subseteq S$, $C_1,C_2 \ne \emptyset $. Then $\text{Cay}(S,C_1) $ and $ \text{Cay}(S,C_2)$ are \textit{colour-permuting isomorphic} if there exists a bijection $f : S \to S$ and a bijection $\varphi : C_1 \to C_2$ such that $f(xs) = \varphi(x)f(s)$ for all $s \in S$ and all $x \in C_1$.
\par Furthermore, we write a colour-permuting isomorphism between $\text{Cay}(S,\allowbreak C_1)$ and $\text{Cay}(S, C_2)$ as $\text{Cay}(S,C_1) \allowbreak \simeq \allowbreak \text{Cay}(S,C_2)$. \allowbreak If $\text{Cay}(S,C_1) \simeq \text{Cay}(S, \allowbreak C_2)$, it is easy to see that $\text{Cay}(S,C_1) \cong \text{Cay}(S,C_2) $. 
\end{definition}

The following results will be used repeatedly.

\begin{proposition}\label{pro: In cyclic group}
\textup{(\cite{LiShaoZeng2026})}
    Let $\mathbb{Z}_r$ be a cyclic group and $C_1, C_2$ be two non-empty subsets of $\mathbb{Z}_r$. Then $\text{Cay}(\mathbb{Z}_r,C_1) \simeq \text{Cay}(\mathbb{Z}_r, C_2)$ if and only if there exists an automorphism $\alpha$ of $\mathbb{Z}_r$ such that $\alpha(C_1) = C_2$.
\end{proposition}

\begin{lemma}\label{lem: cyclic group automorphism group}
\textup{(\cite{DummitFoote2004})}
    The automorphism group of the cyclic group of order $r$ is isomorphic to $U(\mathbb{Z}_r)$, an abelian group of order $\varphi(r)$, where $\varphi$ is Euler's totient function.
\end{lemma}

By Proposition \ref{pro: In cyclic group} and Lemma \ref{lem: cyclic group automorphism group}, we have the following corollary.
\begin{corollary}\label{cor: left multiplication}
    Let $\mathbb{Z}_r$ be a cyclic group and $C_1, C_2$ be two non-empty subsets of $\mathbb{Z}_r$. Then $\text{Cay}(\mathbb{Z}_r, C_1) \simeq \text{Cay}(\mathbb{Z}_r, C_2)$ if and only if there exists $\overline{u} \in U(\mathbb{Z}_r)$ such that $\overline{u} \cdot C_1 = C_2$.
\end{corollary}

Let $P(\mathbb Z_r)$ be the power set of $\mathbb Z_r$. Consider the group action of $U(\mathbb{Z}_r)$ on $P(\mathbb{Z}_r)$ given by
\begin{gather*}
    U(\mathbb Z_r) \times  P(\mathbb Z_r) \to P(\mathbb Z_r) \text{ and } (\overline{a}, \overline{C}) \mapsto \overline{a} \cdot \overline{C} = \{\overline{a} \cdot \overline{c} : \overline{c} \in \overline{C}\},
\end{gather*}
for any $\overline{a} \in U(\mathbb Z_r)$. It is clear that
\begin{gather*}
    \Orb_{U(\mathbb Z_r)}(\overline{C}) = \{\overline{a} \cdot \overline{C} : \overline{a} \in U(\mathbb Z_r)\}. 
\end{gather*}

By this definition, we can obtain the following result.
\begin{corollary}\label{cor: orbit colour permuting isomorphism}
    Let $\overline{C}, \overline{A} \subseteq \mathbb{Z}_r$ and $\overline{C} \ne \emptyset$. Then $\text{Cay}(\mathbb{Z}_r, \overline{C}) \simeq \text{Cay}(\mathbb{Z}_r, \overline{A})$ if and only if $\overline{A} \in \Orb_{U(\mathbb{Z}_r)}(\overline{C})$. 
\end{corollary}

In what follows, we present some results on colour-permuting isomorphisms of Cayley graphs over general finite groups and monoids.

\begin{proposition}\label{pro: In finite group}
    Let $G$ be a finite group and $C_1, C_2$ be two non-empty subsets of $G$. Then $\text{Cay}(G, C_1) \simeq \text{Cay}(G, C_2)$ if and only if $\left\langle C_1 \right\rangle \cong \left\langle C_2 \right\rangle$ and there exists an isomorphism $\alpha$ from $\left\langle C_1 \right\rangle$ to $\left\langle C_2 \right\rangle$ such that $\alpha(C_1) = C_2$.  
\end{proposition}
\begin{proof}
    \textbf{Necessity.} Suppose that $f$ is a colour-permuting isomorphism from $\text{Cay}(G, C_1)$ to $\text{Cay}(G, C_2)$ and $\varphi$ is the corresponding bijection from $C_1$ to $C_2$. For any $s \in G, c \in C_1$, $f(cs) = \varphi(c)f(s)$. Then $f(s) = f(cc^{-1}s) = \varphi(c)f(c^{-1}s)$ and $f(c^{-1}s) = \varphi(c)^{-1}f(s)$. It follows that for any $b \in \left\langle C_1 \right\rangle$, there exist $b_1, b_2, \cdots, b_m \in  C_1 $ such that $b = b_1^{\epsilon_1} \cdot b_2^{\epsilon_2} \cdot \cdots \cdot b_m^{\epsilon_m}$, where each $\epsilon_i \in \{1, -1\}$. Define a mapping $\alpha : \left\langle C_1 \right\rangle \to \left\langle C_2 \right\rangle$ and for any $b = b_1^{\epsilon_1} \cdot b_2^{\epsilon_2} \cdot \cdots \cdot b_m^{\epsilon_m} \in \left\langle C_1 \right\rangle$, $\alpha(b) = \alpha(b_1^{\epsilon_1} \cdot b_2^{\epsilon_2} \cdot \cdots \cdot b_m^{\epsilon_m}) = \varphi(b_1)^{\epsilon_1} \cdot \varphi(b_2)^{\epsilon_2} \cdot \cdots \cdot \varphi(b_m)^{\epsilon_m}$. Suppose that $b = b_1^{\epsilon_1} \cdot b_2^{\epsilon_2} \cdot \cdots \cdot b_m^{\epsilon_m} = d_1^{\xi_1} \cdot d_2^{\xi_2} \cdot \cdots \cdot d_n^{\xi_n}$, where each $b_i, d_i \in C_1$ and each $\epsilon_i, \xi_i \in \{1, -1\}$. For any $s \in G$, 
    \begin{gather*}
        f(bs) = f(b_1^{\epsilon_1} \cdot b_2^{\epsilon_2} \cdot \cdots \cdot b_m^{\epsilon_m} \cdot s) = \varphi(b_1)^{\epsilon_1} \cdot \varphi(b_2)^{\epsilon_2} \cdot \cdots \cdot \varphi(b_m)^{\epsilon_m} \cdot f(s) \\
        = f(d_1^{\xi_1} \cdot d_2^{\xi_2} \cdot \cdots \cdot d_n^{\xi_n} \cdot s) = \varphi(d_1)^{\xi_1} \cdot \varphi(d_2)^{\xi_2} \cdot \cdots \cdot \varphi(d_n)^{\xi_n} \cdot f(s).
    \end{gather*}
    Then $\varphi(b_1)^{\epsilon_1} \cdot \varphi(b_2)^{\epsilon_2} \cdot \cdots \cdot \varphi(b_m)^{\epsilon_m} = \varphi(d_1)^{\xi_1} \cdot \varphi(d_2)^{\xi_2} \cdot \cdots \cdot \varphi(d_n)^{\xi_n}$ and $\alpha$ is well-defined. So it is clear that $\alpha$ is a surjection.
    \par Suppose that $s_1, s_2 \in \left\langle C_1 \right\rangle$ and $s_1  \ne s_2$. Since $f$ is a bijection, $f(s_1x) \ne f(s_2x)$ for any $x \in G$, $\alpha(s_1)f(x) \ne \alpha(s_2)f(x)$ and $\alpha(s_1) \ne \alpha(s_2)$. Thus $\alpha$ is an injection. 
    \par For any $s_1, s_2 \in \left\langle C_1 \right\rangle$, we can assume without loss of generality that $s_1 = b_1^{\epsilon_1} \cdot b_2^{\epsilon_2} \cdot \cdots \cdot b_m^{\epsilon_m}$ and $s_2 = d_1^{\xi_1} \cdot d_2^{\xi_2} \cdot \cdots \cdot d_n^{\xi_n}$. $\alpha(s_1 s_2) = \alpha(b_1^{\epsilon_1} \cdot b_2^{\epsilon_2} \cdot \cdots \cdot b_m^{\epsilon_m} \cdot d_1^{\xi_1} \cdot d_2^{\xi_2} \cdot \cdots \cdot d_n^{\xi_n}) = \varphi(b_1)^{\epsilon_1} \cdot \varphi(b_2)^{\epsilon_2} \cdot \cdots \cdot \varphi(b_m)^{\epsilon_m} \cdot \varphi(d_1)^{\xi_1} \cdot \varphi(d_2)^{\xi_2} \cdot \cdots \cdot \varphi(d_n)^{\xi_n} = \alpha(s_1) \cdot \alpha(s_2)$. In summary, $\alpha$ is an isomorphism from $\left\langle C_1 \right\rangle$ to $\left\langle C_2 \right\rangle$. It follows that $\alpha(C_1) = C_2$. 
    \par \textbf{Sufficiency.} Suppose that there exists an isomorphism $\alpha$ from $\left\langle C_1 \right\rangle$ to $\left\langle C_2 \right\rangle$ and $\alpha(C_1) = C_2$. Then $|\left\langle C_1 \right\rangle| = |\left\langle C_2 \right\rangle|$ and $|G:\left\langle C_1 \right\rangle| = |G:\left\langle C_2 \right\rangle|$. If we fix a representative for each right coset, denoted by $\{a_1, a_2, \cdots, a_m\}$ and $\{b_1, b_2, \cdots, b_m\}$, then every element of $G$ can be written as $ha_i$ for some $h \in \left\langle C_1 \right\rangle$ and this representation is unique. We perform two right coset decompositions of $G$, 
    \begin{gather*}
        G = \bigcup_{i = 1}^{m} \left\langle C_1 \right\rangle \cdot a_i = \bigcup_{i = 1}^{m} \left\langle C_2 \right\rangle \cdot b_i. 
    \end{gather*}
    Define a bijection $\beta$ from $G/\left\langle C_1 \right\rangle$ to $G/\left\langle C_2 \right\rangle$ and $\beta(\left\langle C_1 \right\rangle \cdot a_i) = \left\langle C_2 \right\rangle \cdot b_i$. Define a mapping $f_i$ from $\left\langle C_1 \right\rangle \cdot a_i$ to $\left\langle C_2 \right\rangle \cdot b_i$ by $f_i(ha_i) = \alpha(h)b_i$. Then $f_i$ is a bijection for any $1 \le i \le m$. Define a mapping $f$ from $G$ to $G$ by $f(x) = f_i(x)$ whenever $x \in \left\langle C_1 \right\rangle \cdot a_i$. It follows that $f$ is a bijection. For any $c \in C_1, x \in G$, assume without loss of generality that $cx = ha_i$, 
    \begin{gather*}
        f(cx) = f(ha_i) = \alpha(h)b_i.
    \end{gather*}
    Since $x = c^{-1}ha_i$, $f(x) = f(c^{-1}ha_i) = \alpha(c^{-1}h)b_i$. Since $\alpha$ is an isomorphism, $f(x) = \alpha(c)^{-1}\alpha(h)b_i$. Thus $f(cx) = \alpha(h)b_i = \alpha(c)\alpha(c)^{-1}\alpha(h)b_i = \alpha(c)f(x)$. Since $\alpha(C_1) = C_2$, we have that $\text{Cay}(G, C_1) \simeq \text{Cay}(G, C_2)$. 
\end{proof}

\begin{proposition}
    Let $S$ be a finite monoid and $C_1, C_2$ be two non-empty generating subsets of $S$. Then $\text{Cay}(S, C_1) \simeq \text{Cay}(S, C_2)$ if and only if there exists an automorphism $\alpha$ of $S$ such that $\alpha(C_1) = C_2$. 
\end{proposition}
\begin{proof}
    \textbf{Necessity.} Suppose that $f$ is a colour-permuting isomorphism from $\text{Cay}(S, C_1)$ to $\text{Cay}(S, C_2)$ and $\varphi$ is the corresponding bijection from $C_1$ to $C_2$. For any $s \in S, c \in C_1$, $f(cs) = \varphi(c)f(s)$. 
    \par Define a mapping $\Phi$ from $S$ to $S$ and for any $s \in S$, $\Phi(s) = \Phi(c_1 \cdot c_2 \cdot \cdots \cdot c_m) = \varphi(c_1) \cdot \varphi(c_2) \cdot \cdots \cdot \varphi(c_m)$, where $s$ is represented as $c_1 \cdot c_2 \cdot \cdots \cdot c_m$. It follows that $\Phi(C_1) = C_2$. For any $s \in S$, suppose that $s = c_1 \cdot c_2 \cdot \cdots \cdot c_m = d_1 \cdot d_2 \cdot \cdots \cdot d_n$ and $A = \varphi(c_1) \cdot \varphi(c_2) \cdot \cdots \cdot \varphi(c_m)$, $B = \varphi(d_1) \cdot \varphi(d_2) \cdot \cdots \cdot \varphi(d_n)$. For any $s \in S$, we have that 
    \begin{gather*}
        f(ss'') = f(c_1 \cdot c_2 \cdot \cdots \cdot c_m \cdot s'') = \varphi(c_1) \cdot \varphi(c_2) \cdot \cdots \cdot \varphi(c_m) \cdot f(s'') = A,
    \end{gather*}
    where $s''$ is a preimage of $1$ under $f$, i.e., $f(s'') = 1$.
    Similarly, $f(ss'') = B$. Hence $A = B$ and $\Phi$ is well-defined. So it is clear that $\Phi$ is a surjection.

    For any $s_1, s_2 \in S$ and $s_1 = c_1 \cdot c_2 \cdot \cdots \cdot c_m \ne s_2 = d_1 \cdot d_2 \cdot \cdots \cdot d_n$, we suppose that $\Phi(s_1) = \Phi(s_2)$. Then $\varphi(c_1) \cdot \varphi(c_2) \cdot \cdots \cdot \varphi(c_m) = \varphi(d_1) \cdot \varphi(d_2) \cdot \cdots \cdot \varphi(d_n)$ and $\varphi(c_1) \cdot \varphi(c_2) \cdot \cdots \cdot \varphi(c_m)f(1) = \varphi(d_1) \cdot \varphi(d_2) \cdot \cdots \cdot \varphi(d_n)f(1)$. So $f(s_1) = f(s_2)$. Since $f$ is a bijection, $s_1 = s_2$. Thus $\Phi$ is an injection.

    
    For any $s_1, s_2 \in S$, we can assume without loss of generality that $s_1 = c_1 \cdot c_2 \cdot \cdots \cdot c_m$ and $s_2 = d_1 \cdot d_2 \cdot \cdots \cdot d_n$. Then $\Phi(s_1 s_2) = \Phi(c_1 \cdot c_2 \cdot \cdots \cdot c_m \cdot d_1 \cdot d_2 \cdot \cdots \cdot d_n) = \varphi(c_1) \cdot \varphi(c_2) \cdot \cdots \cdot \varphi(c_m) \cdot  \varphi(d_1) \cdot  \varphi(d_2)  \cdots  \varphi(d_n) =  \Phi(s_1)  \Phi(s_2)$. In summary, $\Phi$ is an automorphism of $S$ and $\Phi(C_1) = C_2$.
    \par \textbf{Sufficiency.} Let $\varphi = \alpha|_{C_1}$. Then, for any $c \in C_1$ and $s \in S$, $\alpha(cs) = \alpha(c)\alpha(s) = \varphi(c)\alpha(s)$. By the definition of colour-permuting isomorphism, we have that $\text{Cay}(S, C_1) \simeq \text{Cay}(S, C_2)$.
\end{proof}

\section{Induced subgraphs of the cyclic part of Cayley graphs over monogenic semigroups}

In this section, we discuss how to obtain the corresponding Cayley graph of a cyclic group from a Cayley graph of a monogenic semigroup.

\begin{definition}\label{def: theta}
    Let $\theta: \left\langle a \right\rangle \to \mathbb{Z}_r$ be a mapping and $\theta(a^k) = \overline{k \pmod{r}}$. 
\end{definition}
It is clear that $\theta$ is a surjection and $\theta|_{\textbf{\textit{CP}}}$ is an isomorphism from $\textbf{\textit{CP}}$ to $\mathbb{Z}_r$.

\begin{definition}\label{def: equivalent point}
    For any $a^u \in \textbf{\textit{NCP}}$, an element $a^v \in \textbf{\textit{CP}}$ is called an \textit{equivalent point} of $a^u$ if there exists $a^k \in \textbf{\textit{CP}}$ such that
    \begin{gather*}
        a^k \cdot a^u = a^k \cdot a^v. 
    \end{gather*}
    Furthermore, for any $a^u \in \textbf{\textit{CP}}$, $a^u$ is its own equivalent point.
\end{definition}

\begin{proposition}\label{pro: equivalent point exist and unique}
    For any $a^u \in \textbf{\textit{NCP}}$, its equivalent point exists and is unique. Furthermore, the equivalent point of $a^u$ is $a^{m+ (u-m\pmod r)}$.
\end{proposition}
\begin{proof}
    Let $s = (u-m)\pmod{r}$. Then there exists $q \in \mathbb{Z}$ such that $u-m = qr +s$, and hence $u - qr = m + s$. It is clear that $u - qr \equiv u \pmod{r}$, so $m + s \equiv u \pmod{r}$. For any $a^k \in \textbf{\textit{CP}}$, $k+ m + s \equiv k + u \pmod{r}$, so $a^k \cdot a^u = a^k \cdot a^{m+ (u-m\pmod r)}$. Thus the equivalent point of $a^u$ is $a^{m+ (u-m\pmod r)}$. 
    \par Suppose that both $a^v$ and $a^{v_1}$ are equivalent points of $a^u$, $a^k \cdot a^u = a^k \cdot a^v = a^k \cdot a^{v_1}$. It is clear that $a^k \cdot a^v, a^k \cdot a^{v_1} \in \textbf{\textit{CP}}$. Then $v \equiv v_1 \pmod{r}$. Since $a^v, a^{v_1} \in \textbf{\textit{CP}}$, $a^v = a^{v_1}$.
\end{proof}

\begin{remark}\label{rem: equivalent point}
    In fact, it is easy to prove that if $a^v$ is an $\textit{equivalent point}$ of the element $a^u$, then $a^k \cdot a^u = a^k \cdot a^v$ for any $a^k \in \textbf{\textit{CP}}$. 
\end{remark}

\begin{proposition}\label{pro: 4}
    For any $a^u \in \left\langle a \right\rangle$, $(a^u, a^{u+1}) \notin \ker \theta$. 
\end{proposition}
\begin{proof}
    Suppose that $(a^u, a^{u+1}) \in \ker \theta$. Then $u \equiv u + 1 \pmod{r}$. This implies $r = 1$, contradicting the assumption $r \ge 2$.
\end{proof}

Write $m-1 = qr+s, 0 \le s < r$,
and let $R_s=\{\overline{1}, \overline{2}, \ldots, \overline{s}\} \subseteq \mathbb{Z}_r$. It follows that if $s = 0$, then $R_s = \emptyset$. 

For each positive integer $1 \le t \le r$, define
\begin{gather*}
    F_t = 
    \begin{cases}
        \{a^u \in \textbf{\textit{NCP}} : \theta(a^u) = \overline{t}\}, & \text{if } t \le m-1, \\
        \emptyset, & \text{if } t > m-1.
    \end{cases}\\
    \widehat{F}_t = \{a^u \in \left\langle a \right\rangle : \theta(a^u) = \overline{t}\}. 
\end{gather*}

Next, 
\begin{gather*}
    \textbf{\textit{NCP}}/\ker\theta = \{F_t : F_t \ne \emptyset\}, \quad |\textbf{\textit{NCP}}/\ker\theta|= \min(m-1,r). \\
    \langle a\rangle/\ker\theta = \{\widehat{F}_t : \overline{t} \in \mathbb{Z}_r\}, \quad |\langle a\rangle/\ker\theta|= r.
\end{gather*}

All elements of a non-empty class $F_t$ have the same equivalent
point. Conversely, two elements of $\textbf{\textit{NCP}}$ have the same equivalent
point if and only if they lie in the same set $F_t$. Moreover,
\begin{gather*}
    |F_t| = 
    \begin{cases}
        q + 1, & \overline{t} \in R_s. \\
        q, & \overline{t} \notin R_s.
    \end{cases}
    \text{ and }
    |\widehat{F}_t| = 
    \begin{cases}
        q + 2, & \overline{t} \in R_s. \\
        q + 1, & \overline{t} \notin R_s.
    \end{cases}
\end{gather*}

\begin{figure}[t]
    \centering
    \renewcommand{\arraystretch}{1.4}
    \begin{tabular}{|c|c|c|c|c|c|c|c|}
      \hline
      $\widehat{F}_1$ & $\widehat{F}_2$ & $\widehat{F}_3$ & $\cdots$ & $\cdots$ & $\cdots$ & $\cdots$ & $\widehat{F}_r$ \\ \hline
      $a$      & $a^2$      & $a^3$      & $\cdots$ & $\cdots$ & $\cdots$ & $\cdots$ & $a^r$      \\ \hline
      $a^{r+1}$    & $a^{r+2}$    & $a^{r+3}$    & $\cdots$ & $\cdots$ & $\cdots$ & $\cdots$ & $a^{2r}$     \\ \hline
      $a^{2r+1}$   & $a^{2r+2}$   & $a^{2r+3}$   & $\cdots$ & $\cdots$ & $\cdots$ & $\cdots$ & $a^{3r}$     \\ \hline
      $\vdots$ & $\vdots$ & $\vdots$ & $\cdots$ & $\cdots$ & $\cdots$ & $\cdots$ & $\vdots$ \\ \hline
      $a^{qr+1}$   & $a^{qr+2}$   & $a^{qr+3}$   & $\cdots$ & $a^{qr+s}$ & $a^{m}$ & $\cdots$   & $\cdots$    \\ \hline
      $\cdots$   & $\cdots$   & $\cdots$   & $\cdots$ & $a^{m+r-1}$ & $\quad$ & $\quad$   & $\quad$    \\ \hline
    \end{tabular}
    \caption{Schematic classification of $\langle a\rangle/\ker\theta$}
    \label{fig:array-qr-s}
\end{figure}

It follows from the above analysis that each column in Figure \ref{fig:array-qr-s} is a class in $\langle a\rangle/\ker\theta$.

\begin{lemma}\label{lem: theta preserves the operation}
    For any $a^u, a^v \in \left\langle a \right\rangle$, $\theta(a^v \cdot a^u) = \theta(a^v) + \theta(a^u)$. 
\end{lemma}
\begin{proof}
    For any $a^u, a^v \in \left\langle a \right\rangle$, we have that 
    \begin{gather*}
        \theta(a^v \cdot a^u) = \theta(a^{v+u}) = \overline{(v + u) \pmod{r}} = \\
        \overline{v \pmod{r}} + \overline{u \pmod{r}} = \theta(a^v) + \theta(a^u).
    \end{gather*}
\end{proof}

The notion of colour-permuting isomorphism in Definition \ref{def: colour-permuting isomorphic} was formulated for two Cayley graphs on the same finite semigroup. In the reduction argument below, however, $\text{Cay}(\left\langle a \right\rangle, C)[\textbf{\textit{CP}}]$ and $\text{Cay}(\mathbb Z_r,\theta(C))$ have different vertex sets. We therefore introduce a more general notion of colour-permuting isomorphism between Cayley graphs over two possibly different semigroups. 

\begin{definition}
Let $S, T$ be finite semigroups and let $\emptyset \ne C\subseteq S$ and $\emptyset \ne D\subseteq T$. We say that $\text{Cay}(S, C)$ and $\text{Cay}(T,D)$ are \textit{generalized colour-permuting isomorphic} if there exist bijections
$f : S \to T$ and $\varphi : C \to D$ such that for any $c \in C$ and $s \in S$,
\begin{gather*}
    f(cs) = \varphi(c) f(s).
\end{gather*}
We write $\text{Cay}(S,C) \simeq_{\text{gci}} \text{Cay}(T,D)$.
\end{definition}

This definition contains Definition \ref{def: colour-permuting isomorphic} as the special case $S=T$.

Define a mapping $\rho$ from $\left\langle a \right\rangle$ to $\textbf{\textit{CP}}$ and for any $s \in \left\langle a \right\rangle$, $\rho(s)$ is the equivalent point of $s$. For brevity, we write $C^{\rho} = \{\rho(c) : c \in C\}$, where $C$ is a non-empty subset of $\left\langle a \right\rangle$.

Let $C \subseteq \langle a \rangle$. If $c_1, c_2 \in C$ share the same equivalent point, then $c_1s = c_2s$ for all $s \in \textbf{\textit{CP}}$, so they define exactly the same directed edges in the induced subgraph on $\textbf{\textit{CP}}$. Since the Cayley graphs considered in this paper are simple directed graphs and multiple edges are indistinguishable, we identify these two connection colours as a single colour on $\textbf{\textit{CP}}$. In what follows, whenever we discuss colour-permuting isomorphisms involving $\text{Cay}(\left\langle a \right\rangle, C)[\textbf{\textit{CP}}]$, we adopt this canonical colour identification. Consequently, even if the connection sets of two Cayley graphs have different cardinalities, a colour-permuting isomorphism may still exist in this sense via the above colour identification. We call $\text{Cay}(\textbf{\textit{CP}}, C^{\rho})$ the colour-reduced digraph associated with $\text{Cay}(\left\langle a \right\rangle, C)[\textbf{\textit{CP}}]$. Its colours are the elements of $C^{\rho}$. This reduction preserves the underlying digraph, but it identifies colours having the same action on $\textbf{\textit{CP}}$.

\begin{lemma}\label{lem: equivalent point colour permuting isomorphism}
    For any $C \subseteq \left\langle a \right\rangle$ and $C \ne \emptyset$,  
    \begin{gather*}
        \text{Cay}(\left\langle a \right\rangle, C)[\textbf{\textit{CP}}] = \text{Cay}(\left\langle a \right\rangle, C^{\rho})[\textbf{\textit{CP}}] = \text{Cay}(\textbf{\textit{CP}}, C^{\rho}).
    \end{gather*}
\end{lemma}
\begin{proof}
    For any $a^u, a^v \in \left\langle a \right\rangle$, if $a^u$ and $a^v$ have the same equivalent point, then they generate the same arcs on $\text{Cay}(\left\langle a \right\rangle, C)[\textbf{\textit{CP}}]$. Since $C^{\rho}$ is the set of the equivalent points of every element in $C$, we have that $\text{Cay}(\left\langle a \right\rangle, C)[\textbf{\textit{CP}}] = \text{Cay}(\left\langle a \right\rangle, C^{\rho})[\textbf{\textit{CP}}]$. 
\end{proof}

In what follows, we present an example.
\begin{example}\label{exa: 1}
    Let $m = 3, r = 2$. Then 
    \begin{gather*}
        \left\langle a \right\rangle = \{a, a^2, a^3, a^4\} \text{ and } a^5 = a^3.
    \end{gather*}
    Based on the discussion above, $\textbf{\textit{NCP}} = \{a, a^2\}$, $\textbf{\textit{CP}} = \{a^3, a^4\}$. Take $C = \{a, a^3\}$. Then $C^{\rho} = \{a^3\}$. The colours $a$ and $a^3$ induce the same action on $\textbf{\textit{CP}}$, but remain distinct in the original coloured object. Figure \ref{fig:colour-identification-example} illustrates their identification in the colour-reduced digraph. The original induced digraph and its reduction have the same underlying arcs; the reduction changes the colour set from $\{a,a^3\}$ to $\{a^3\}$.
    \begin{figure}[t]
    \centering
    \begin{tikzpicture}[
        scale=0.95,
        vertex/.style={
            circle,
            draw=black!70,
            fill=blue!10,
            minimum size=10mm,
            inner sep=0pt,
            font=\large
        },
        edge a/.style={
            -{Latex[length=2.2mm]},
            thick,
            blue!70!black
        },
        edge a3/.style={
            -{Latex[length=2.2mm]},
            thick,
            red!75!black
        },
        merged edge/.style={
            -{Latex[length=2.2mm]},
            very thick,
            black
        },
        graph label/.style={
            font=\small,
            align=center
        },
        legend text/.style={
            font=\small
        }
    ]

    \node[vertex] (L3) at (-4.3,0) {$a^3$};
    \node[vertex] (L4) at (-1.3,0) {$a^4$};

    \draw[edge a, bend left=22]
        (L3) to
        node[above=2pt, fill=white, inner sep=1pt, font=\small] {$a$}
        (L4);

    \draw[edge a, bend left=22]
        (L4) to
        node[above=2pt, fill=white, inner sep=1pt, font=\small] {$a$}
        (L3);

    \draw[edge a3, bend left=62]
        (L3) to
        node[above=2pt, fill=white, inner sep=1pt, font=\small]
            {$a^3$}
        (L4);

    \draw[edge a3, bend left=62]
        (L4) to
        node[above=2pt, fill=white, inner sep=1pt, font=\small]
            {$a^3$}
        (L3);

    \node[graph label] at (-2.5,-2.35)
        {$\mathrm{Cay}(\langle a\rangle,\{a,a^3\})[\textbf{\textit{CP}}]$};

    \draw[-{Latex[length=2.5mm]}, thick, black!65]
        (0.35,0) -- (2.25,0)
        node[midway, above=2pt, graph label]
            {identify colours \(a\) and \(a^3\)};

    \node[vertex] (R3) at (4,0) {$a^3$};
    \node[vertex] (R4) at (7,0) {$a^4$};

    \draw[merged edge, bend left=22]
        (R3) to
        node[above=2pt, fill=white, inner sep=1pt, font=\small]
            {$a\sim a^3$}
        (R4);

    \draw[merged edge, bend left=22]
        (R4) to
        node[above=2pt, fill=white, inner sep=1pt, font=\small]
            {$a\sim a^3$}
        (R3);

    \node[graph label] at (5.5,-2.35)
        {$\mathrm{Cay}(\langle a\rangle,\{a^3\})[\textbf{\textit{CP}}]$};

    \begin{scope}[shift={(-3.5,-3.45)}]
        \draw[edge a] (0,0) -- (0.9,0);
        \node[right=3pt, legend text] at (0.9,0)
            {colour \(a\)};

        \draw[edge a3] (3.2,0) -- (4.1,0);
        \node[right=3pt, legend text] at (4.1,0)
            {colour \(a^3\)};

        \draw[merged edge] (6.7,0) -- (7.6,0);
        \node[right=3pt, legend text] at (7.6,0)
            {identified colour};
    \end{scope}

    \end{tikzpicture}

    \caption{The graph $\text{Cay}(\left\langle a \right\rangle, C)[\textbf{\textit{CP}}]$ and $\text{Cay}(\left\langle a \right\rangle, \{a^3\})[\textbf{\textit{CP}}]$ in Example \ref{exa: 1}.}
    \label{fig:colour-identification-example}
    \end{figure}
    It follows from Figure \ref{fig:colour-identification-example} that our colour identification is natural in the sense of simple directed graphs.

\end{example}

\begin{theorem}\label{the: reduction}
    For any $C \subseteq \left\langle a \right\rangle$ and $C \ne \emptyset$, 
    \begin{gather*}
        \text{Cay}(\left\langle a \right\rangle, C)[\textbf{\textit{CP}}] = \text{Cay}(\left\langle a \right\rangle, C^{\rho})[\textbf{\textit{CP}}] = \text{Cay}(\textbf{\textit{CP}}, C^{\rho}) \simeq_{\mathrm{gci}} \text{Cay}(\mathbb{Z}_r, \theta(C)).
    \end{gather*}
\end{theorem}
\begin{proof}
    It is clear that $\theta$ is a bijection from $C^{\rho}$ to $\theta(C)$. By Lemma \ref{lem: theta preserves the operation}, we have that $\text{Cay}(\left\langle a \right\rangle, \allowbreak C^{\rho})[\textbf{\textit{CP}}] \allowbreak \simeq_{\text{gci}} \allowbreak \text{Cay}(\mathbb{Z}_r, \theta(C))$. By Lemma \ref{lem: equivalent point colour permuting isomorphism}, $\text{Cay}(\left\langle a \right\rangle, \allowbreak C)[\textbf{\textit{CP}}] \allowbreak = \allowbreak \text{Cay}(\left\langle a \right\rangle, \allowbreak C^{\rho})[\textbf{\textit{CP}}] = \text{Cay}(\textbf{\textit{CP}}, C^{\rho})$. 
\end{proof}

For the remainder of the paper, the colour sets of induced subgraphs on $\textbf{\textit{CP}}$ are always understood under this identification. That is, for such a connection set $C$, we can find the set $C^{\rho}$ of all such equivalent points such that $\text{Cay}(\left\langle a \right\rangle, C^{\rho})[\textbf{\textit{CP}}] = \text{Cay}(\textbf{\textit{CP}}, C^{\rho})$. Then the colour-permuting isomorphism concerning $\text{Cay}(\left\langle a \right\rangle, C)[\textbf{\textit{CP}}]$ is always understood as the colour-permuting isomorphism concerning $\text{Cay}(\textbf{\textit{CP}}, C^{\rho})$.


\section{From Cayley graphs of cyclic groups to Cayley graphs of monogenic semigroups}

In this section, we fix $m,r\geq2$ and let $S=\langle a\mid a^{m+r}=a^m\rangle$. Given a non-empty connection set $\overline{C} \subseteq \mathbb Z_r$, we determine all non-empty connection sets $N \subseteq S$ whose colour-reduced cyclic-part digraphs are generalized colour-permuting isomorphic to $\operatorname{Cay}(\mathbb Z_r, \overline{C})$.



For arbitrary $\overline{C} \subseteq \mathbb{Z}_r$, let $K(\overline{C}) = \{\emptyset \ne N \subseteq \left\langle a \right\rangle : \text{Cay}(\textbf{\textit{CP}}, N^{\rho}) \simeq_{\text{gci}} \text{Cay}(\mathbb{Z}_r, \overline{C})\}$. According to the preceding discussion, when monogenic semigroups are classified in this way, each element of $\theta^{-1}(\overline{C})$ corresponds to a distinct class, where, for brevity, we write $\theta^{-1}=\theta|_{\textbf{\textit{CP}}}^{-1}$. Define a mapping $\mathscr{P}$ from $2^{\left\langle a \right\rangle}$ to $2^{\left\langle a \right\rangle/\ker \theta}$ and for any $C \subseteq \left\langle a \right\rangle$, $\mathscr{P}(C)$ is the family of all classes corresponding to the elements of $C$. That means $\mathscr{P}(C) = \{\widehat{F}_t : \overline{t} \in \theta(C)\}$. 

\begin{lemma}\label{lem: theta and P}
    Let $B \subseteq \left\langle a \right\rangle, \overline{A} \subseteq \mathbb{Z}_r$ and $B, \overline{A} \ne \emptyset$. Then $\mathscr{P}(B) = \mathscr{P}(\theta^{-1}(\overline{A}))$ if and only if $\theta(B) = \overline{A}$. 
\end{lemma}
\begin{proof}
    Suppose that $\mathscr{P}(B) = \mathscr{P}(\theta^{-1}(\overline{A}))$. Then the elements in $B$ and $\theta^{-1}(\overline{A})$ have the same $\ker \theta$-classes. By the definition of $\theta$, $\theta(B) \allowbreak = \allowbreak \theta(\theta^{-1}(\overline{A})) \allowbreak = \allowbreak \overline{A}$. 
    \par Suppose that $\theta(B) = \overline{A}$. Then the elements in $B$ and $\theta^{-1}(\overline{A})$ have the same $\ker \theta$-classes. \allowbreak Thus $\mathscr{P}(B) = \mathscr{P}(\theta^{-1}(\overline{A}))$. 
\end{proof}

\begin{theorem}\label{the: cardinality}
    For any $\overline{C} \subseteq \mathbb{Z}_r$, $\overline{C} \ne \emptyset$ and $m \ge 2$, 
    \begin{gather*}
    |K(\overline{C})| = \sum_{\overline{A} \in \Orb_{U(\mathbb{Z}_r)}(\overline{C})} \left( \prod_{p \in \mathscr{P}(\theta^{-1}(\overline{A}))}(2^{|p|}-1) \right).
    \end{gather*}
\end{theorem}
\begin{proof}
    Let $H = \{B \in 2^{\left\langle a \right\rangle} : \exists \overline{A} \in \Orb_{U(\mathbb{Z}_r)}(\overline{C}), \mathscr{P}(B) = \mathscr{P}(\theta^{-1}(\overline{A}))\}$. Clearly, $H \subseteq 2^{\left\langle a \right\rangle}$ and $\theta^{-1}(\overline{A}) \in H$. Fix $\overline{A} \in \Orb_{U(\mathbb{Z}_r)}(\overline{C})$, we arbitrarily choose at least one element from each class in $\mathscr{P}(\theta^{-1}(\overline{A}))$, the subset $B$ thus obtained necessarily satisfies $\mathscr{P}(B) = \mathscr{P}(\theta^{-1}(\overline{A}))$. The number of subsets $B$ satisfying $\mathscr{P}(B) = \mathscr{P}(\theta^{-1}(\overline{A}))$ is 
    \begin{gather*}
        \prod_{p \in \mathscr{P}(\theta^{-1}(\overline{A}))}(2^{|p|}-1). 
    \end{gather*}
    Thus 
    \begin{gather*}
        |H| = \sum_{\overline{A} \in \Orb_{U(\mathbb{Z}_r)}(\overline{C})} \left( \prod_{p \in \mathscr{P}(\theta^{-1}(\overline{A}))}(2^{|p|}-1) \right).
    \end{gather*}
    \par By the definition of $H$, for any $B \in H$, there exists an $\overline{A} \in \Orb_{U(\mathbb{Z}_r)}(\overline{C})$ such that $\mathscr{P}(B) = \mathscr{P}(\theta^{-1}(\overline{A}))$. By Lemma \ref{lem: theta and P}, $\theta(B) = \overline{A}$. By Theorem \ref{the: reduction}, $\text{Cay}(\textbf{\textit{CP}}, B^{\rho})  \simeq_{\text{gci}} \text{Cay}(\mathbb{Z}_r, \overline{A})$. By Corollary \ref{cor: orbit colour permuting isomorphism}, we know $\text{Cay}(\mathbb{Z}_r, \overline{A}) \simeq \text{Cay}(\mathbb{Z}_r, \overline{C})$. Thus $\text{Cay}(\textbf{\textit{CP}}, B^{\rho}) \simeq_{\text{gci}} \text{Cay}(\mathbb{Z}_r, \overline{C})$. Hence $B \in K(\overline{C})$. 
    \par For any $B \in K(\overline{C})$, $\text{Cay}(\textbf{\textit{CP}}, B^{\rho}) \simeq_{\text{gci}} \text{Cay}(\mathbb{Z}_r, \overline{C})$. By Theorem \ref{the: reduction}, $\text{Cay}(\textbf{\textit{CP}}, B^{\rho}) \simeq_{\text{gci}} \text{Cay}(\mathbb{Z}_r, \theta(B))$. Then $\text{Cay}(\mathbb{Z}_r, \theta(B)) \simeq \text{Cay}(\mathbb{Z}_r, \overline{C})$. By Corollary \ref{cor: orbit colour permuting isomorphism}, $\theta(B) \in \Orb_{U(\mathbb{Z}_r)}(\overline{C})$. So there exists an $\overline{A} \in \Orb_{U(\mathbb{Z}_r)}(\overline{C})$ such that $\mathscr{P}(B) = \mathscr{P}(\theta^{-1}(\overline{A}))$. Consequently, $B \in H$. Thus $H = K(\overline{C})$ and 
    \begin{gather*}
        |K(\overline{C})| = \sum_{\overline{A} \in \Orb_{U(\mathbb{Z}_r)}(\overline{C})} \left( \prod_{p \in \mathscr{P}(\theta^{-1}(\overline{A}))}(2^{|p|}-1) \right).
    \end{gather*}
\end{proof}

For any $\overline{C} \subseteq \mathbb{Z}_r$, it is clear that 
\begin{gather*}
    \Stab_{U(\mathbb{Z}_r)}(\overline{C}) = \{\overline{u} \in U(\mathbb{Z}_r) : \overline{u} \cdot \overline{C} = \overline{C}\}.
\end{gather*}

\begin{corollary}\label{cor: 2}
    For any $\overline{C} \subseteq \mathbb{Z}_r$, $\overline{C} \ne \emptyset$ and $m \ge 2$, 
    \begin{gather*}
        K(\overline{C}) = \bigsqcup_{\overline{A} \in \Orb_{U(\mathbb{Z}_r)}(\overline{C})} \left\{\bigcup_{\overline{t} \in \overline{A}} \overline{C}_t : \emptyset \ne \overline{C}_t \subseteq \widehat{F}_t\right\}\\
        |K(\overline{C})| = \sum_{\overline{A} \in \Orb_{U(\mathbb{Z}_r)}(\overline{C})} \left( \prod_{\overline{t} \in \overline{A}}(2^{|\widehat{F}_t|}-1) \right)\\
        = \frac{1}{|\Stab_{U(\mathbb{Z}_r)}(\overline{C})|}\sum_{\overline{u} \in U(\mathbb{Z}_r)} \left(\prod_{\overline{t} \in \overline{u} \cdot \overline{C}} \left(2^{|\widehat{F}_t|}-1\right)\right).
    \end{gather*}
\end{corollary}
\begin{proof}
    Using the notation and argument in the proof of Theorem \ref{the: cardinality}, without introducing the mapping $\mathscr{P}$, we can obtain that 
    \begin{gather*}
        H = \bigsqcup_{\overline{A} \in \Orb_{U(\mathbb{Z}_r)}(\overline{C})} \left\{\bigcup_{\overline{t} \in \overline{A}} \overline{C}_t : \emptyset \ne \overline{C}_t \subseteq \widehat{F}_t\right\}\\
        |H| = \sum_{\overline{A} \in \Orb_{U(\mathbb{Z}_r)}(\overline{C})} \left( \prod_{\overline{t} \in \overline{A}}(2^{|\widehat{F}_t|}-1) \right).
    \end{gather*}
    Since $K(\overline{C}) = H$, we have the desired result.
    By the orbit-stabilizer theorem, each orbit element $\overline{A} = \overline{u} \cdot \overline{C}$ is the image of exactly $|\Stab_{U(\mathbb{Z}_r)}(\overline{C})|$ elements of the group. So
    \begin{gather*}
        \sum_{\overline{u} \in U(\mathbb{Z}_r)} f(\overline{u} \cdot \overline{C}) = \sum_{\overline{A} \in \Orb_{U(\mathbb{Z}_r)}(\overline{C})}\ \sum_{\substack{\overline{u} \in U(\mathbb{Z}_r)\\ \overline{u} \cdot \overline{C} = \overline{A}}} f(\overline{A}) \\
        = \sum_{\overline{A} \in \Orb_{U(\mathbb{Z}_r)}(\overline{C})} |\Stab_{U(\mathbb{Z}_r)}(\overline{A})| f(\overline{A}).
    \end{gather*}
    Let $f(\overline{A})=\prod_{\overline{t}\in \overline{A}}(2^{|\widehat{F}_t|}-1)$. Dividing both sides by $|\Stab_{U(\mathbb{Z}_r)}(\overline{C})|$ yields the identity. Therefore,  
    \begin{gather*}
        \sum_{\overline{A} \in \Orb_{U(\mathbb{Z}_r)}(\overline{C})} \left( \prod_{\overline{t} \in \overline{A}}(2^{|\widehat{F}_t|}-1) \right)\\
        = \frac{1}{|\Stab_{U(\mathbb{Z}_r)}(\overline{C})|}\sum_{\overline{u} \in U(\mathbb{Z}_r)} \left(\prod_{\overline{t} \in \overline{u} \cdot \overline{C}} \left(2^{|\widehat{F}_t|}-1\right)\right).
    \end{gather*}
\end{proof}

\begin{corollary}\label{cor: 3}
    If $r \mid (m - 1)$, then 
    \begin{gather*}
        |K(\overline{C})| = \frac{|U(\mathbb{Z}_r)|}{|\Stab_{U(\mathbb{Z}_r)}(\overline{C})|} (2^{q+1}-1)^{|\overline{C}|}.
    \end{gather*}
\end{corollary}
\begin{proof}
    Suppose $r \mid m-1$. Using the structure of $\langle a\rangle/\ker\theta$, we have $|\widehat{F}_t| = q+1$ for all $\overline{t} \in \mathbb{Z}_r$, 
    \begin{gather*}
        |K(\overline{C})| = \frac{1}{|\Stab_{U(\mathbb{Z}_r)}(\overline{C})|}\sum_{\overline{u} \in U(\mathbb{Z}_r)}  \left(2^{q+1}-1\right)^{|\overline{C}|} = \frac{|U(\mathbb{Z}_r)|}{|\Stab_{U(\mathbb{Z}_r)}(\overline{C})|} (2^{q+1}-1)^{|\overline{C}|}.
    \end{gather*}
\end{proof}


From the above results, for a fixed Cayley graph $\text{Cay}(\mathbb{Z}_r,C)$ and a fixed index $m$, we can construct connection subsets of the corresponding monogenic semigroup whose colour-reduced induced digraphs on the cyclic part are generalized colour-permuting isomorphic to $\text{Cay}(\mathbb{Z}_r,C)$. Moreover, the counting formula gives the number of non-empty connection subsets satisfying the stated condition on the fixed monogenic semigroup. It does not count distinct underlying digraphs or isomorphism classes of the full Cayley graphs.

\section{Example}

Let $m=5$ and $r=3$. Then
\begin{gather*}
    \langle a\rangle=\{a,a^2,a^3,a^4,a^5,a^6,a^7\},
    \qquad a^8=a^5,   
\end{gather*}
and 
\begin{gather*}
    \textbf{\textit{NCP}}=\{a,a^2,a^3,a^4\},
\qquad
\textbf{\textit{CP}}=\{a^5,a^6,a^7\}. 
\end{gather*}
The $\ker \theta$-classes are
\begin{gather*}
    \textbf{\textit{NCP}}/\ker \theta = \{\{a^3\}, \{a, a^4\}, \{a^2\}\}, \\
    \langle a \rangle/\ker \theta = \{\{a^3, a^6\}, \{a, a^4, a^7\}, \{a^2, a^5\}\}. 
\end{gather*}
Take the connection set $N=\{a,a^4\}$ and $N^{\rho} = \{a^7\}$. Then
\begin{gather*}
    \text{Cay}(\langle a\rangle, \{a,a^4\})[\textbf{\textit{CP}}] = \text{Cay}(\textbf{\textit{CP}}, \{a^7\}) \simeq_{\text{gci}} \mathrm{Cay}(\mathbb{Z}_3, \{\overline{1}\}).
\end{gather*}

Now fix $\overline{C}= \{\overline{1}\} \subseteq \mathbb{Z}_3$.
Since \(U(\mathbb{Z}_3)=\{\overline{1}, \overline{2}\}\), we have $\Orb_{U(\mathbb Z_3)}(\{\overline{1}\}) = \bigl\{ \{\overline{1}\}, \{\overline{2}\}\bigr\}$.
Therefore, by Theorem \ref{the: cardinality}, 
\begin{gather*}
    |K(\{\overline{1}\})| = (2^{|\{a, a^4, a^7\}|}-1) + (2^{|\{a^2, a^5\}|}-1)\\
    = (2^3-1)+(2^2-1) = 10.
\end{gather*}
Equivalently,
\begin{gather*}
    K(\{\overline{1}\}) = \bigl\{\{a\}, \{a^4\}, \{a^7\}, \{a,a^4\}, \\
    \{a,a^7\}, \{a^4,a^7\}, \{a,a^4,a^7\}, \{a^2\}, \{a^5\}, \{a^2,a^5\}\bigr\}.
\end{gather*}

Next, we present the graphs of $\text{Cay}(\left\langle a \right\rangle, \{a\})$ and $\text{Cay}(\left\langle a \right\rangle, \{a, a^4, a^7\})$.

\begin{figure}[H]
    \centering
    \begin{tikzpicture}[
        scale=0.9,
        vertex/.style={
            circle,
            draw,
            fill=blue!12,
            minimum size=8mm,
            inner sep=0pt
        },
        edgeA/.style={-{Latex[length=2mm]}, thick, blue},
        edgeA4/.style={-{Latex[length=2mm]}, thick, red},
        edgeA7/.style={-{Latex[length=2mm]}, thick, green!60!black},
        every node/.style={font=\small}
    ]

    \begin{scope}[shift={(0,0)}]
        \node[vertex] (L1) at (-1.6,1.6)   {$a$};
        \node[vertex] (L2) at (1.6,1.6)   {$a^2$};
        \node[vertex] (L3) at (1.6,-1.6)    {$a^3$};
        \node[vertex] (L4) at (-1.6,-1.6)    {$a^4$};
        \node[vertex] (L5) at (0,1)    {$a^5$};
        \node[vertex] (L6) at (0.9,-0.5)   {$a^6$};
        \node[vertex] (L7) at (-0.9,-0.5)   {$a^7$};

        \draw[edgeA] (L1) -- (L2);
        \draw[edgeA] (L2) -- (L3);
        \draw[edgeA] (L3) -- (L4);
        \draw[edgeA, bend left=30] (L4) to (L5);
        \draw[edgeA] (L5) -- (L6);
        \draw[edgeA] (L6) -- (L7);
        \draw[edgeA] (L7) -- (L5);

        \begin{scope}[shift={(-0.5,-2.5)}]
            \draw[edgeA] (0,0) -- (0.8,0)
                node[right,black] {$a$};
        \end{scope}

        \node at (0,-3.0)
            {$\mathrm{Cay}(\langle a \rangle,\{a\})$};
    \end{scope}

    \begin{scope}[shift={(0,0)}]
        \node[vertex] (Q1) at (6.4,1.6)   {$a$};
        \node[vertex] (Q2) at (9.6,1.6)   {$a^2$};
        \node[vertex] (Q3) at (9.6,-1.6)    {$a^3$};
        \node[vertex] (Q4) at (6.4,-1.6)    {$a^4$};
        \node[vertex] (Q5) at (8,1)    {$a^5$};
        \node[vertex] (Q6) at (8.9,-0.5)   {$a^6$};
        \node[vertex] (Q7) at (7.1,-0.5)   {$a^7$};

        \draw[edgeA] (Q1) -- (Q2);
        \draw[edgeA] (Q2) -- (Q3);
        \draw[edgeA] (Q3) -- (Q4);
        \draw[edgeA, bend left=30] (Q4) to (Q5);
        \draw[edgeA, bend left=20] (Q5) to (Q6);
        \draw[edgeA, bend left=20] (Q6) to (Q7);
        \draw[edgeA, bend left=20] (Q7) to (Q5);

        \draw[edgeA4, bend left=10] (Q1) to (Q5);
        \draw[edgeA4, bend left=10] (Q2) to (Q6);
        \draw[edgeA4, bend left=10] (Q3) to (Q7);
        \draw[edgeA4, bend left=40] (Q4) to (Q5);
        \draw[edgeA4] (Q5) -- (Q6);
        \draw[edgeA4] (Q6) -- (Q7);
        \draw[edgeA4] (Q7) -- (Q5);

        \draw[edgeA7, bend right=10] (Q1) to (Q5);
        \draw[edgeA7] (Q2) -- (Q6);
        \draw[edgeA7] (Q3) -- (Q7);
        \draw[edgeA7, bend left=50] (Q4) to (Q5);
        \draw[edgeA7, bend right=20] (Q5) to (Q6);
        \draw[edgeA7, bend right=20] (Q6) to (Q7);
        \draw[edgeA7, bend right=20] (Q7) to (Q5);

        \begin{scope}[shift={(5,-2.5)}]
            \draw[edgeA] (0,0) -- (0.8,0)
                node[right,black] {$a$};
            \draw[edgeA4] (2.2,0) -- (3.0,0)
                node[right,black] {$a^4$};
            \draw[edgeA7] (4.4,0) -- (5.2,0)
                node[right,black] {$a^7$};
        \end{scope}

        \node at (8,-3.0)
            {$\mathrm{Cay}(\langle a\rangle,\{a,a^4,a^7\})$};
    \end{scope}

    \end{tikzpicture}

    \caption{The Cayley graphs of $\text{Cay}(\left\langle a \right\rangle, \{a\})$ and $\text{Cay}(\left\langle a \right\rangle, \{a, a^4, a^7\})$.}
    \label{fig:monogenic-cayley-C1-C2}
\end{figure}


\begin{thebibliography}{00}

\bibitem{Biggs1993}
Biggs, N.,
\textit{Algebraic Graph Theory},
2nd ed.,
Cambridge University Press, Cambridge, 1993.


\bibitem{WitteGallian1984}
Witte, D. and Gallian, J. A.,
\textit{A survey: Hamiltonian cycles in Cayley graphs},
Discrete Mathematics, 51 (1984), no. 3, 293--304.

\bibitem{GhaderpourMorris2014}
Ghaderpour, E. and Morris, D. W.,
\textit{Cayley graphs on nilpotent groups with cyclic commutator subgroup are Hamiltonian},
Ars Mathematica Contemporanea, 7 (2014), no. 1, 55--72.

\bibitem{CurranGallian1996}
Curran, S. J. and Gallian, J. A.,
\textit{Hamiltonian cycles and paths in Cayley graphs and digraphs---a survey},
Discrete Mathematics, 156 (1996), no. 1-3, 1--18.

\bibitem{PakRadoicic2009}
Pak, I. and Radoi\v{c}i\'{c}, R.,
\textit{Hamiltonian paths in Cayley graphs},
Discrete Mathematics, 309 (2009), no. 17, 5501--5508.



\bibitem{Godsil1981}
Godsil, C. D.,
\textit{On the full automorphism group of a graph},
Combinatorica, 1 (1981), no. 3, 243--256.

\bibitem{ImrichWatkins1976}
Imrich, W. and Watkins, M. E.,
\textit{On automorphism groups of Cayley graphs},
Periodica Mathematica Hungarica, 7 (1976), no. 3-4, 243--258.

\bibitem{Praeger1999}
Praeger, C. E.,
\textit{Finite normal edge-transitive Cayley graphs},
Bulletin of the Australian Mathematical Society, 60 (1999), no. 2, 207--220.

\bibitem{Kelarev2003}
Kelarev, A. V.,
\textit{Graph Algebras and Automata},
Marcel Dekker, New York, 2003.

\bibitem{KelarevPraeger2003}
Kelarev, A. V. and Praeger, C. E.,
\textit{On transitive Cayley graphs of groups and semigroups},
European Journal of Combinatorics, 24 (2003), no. 1, 59--72.


\bibitem{LuoHaoClarke2011}
Luo, Y., Hao, Y. and Clarke, G. T.,
\textit{On the Cayley graphs of completely simple semigroups},
Semigroup Forum, 82 (2011), no. 2, 288--295.

\bibitem{HaoGaoLuo2011}
Hao, Y., Gao, X. and Luo, Y.,
\textit{On Cayley Graphs of Symmetric Inverse Semigroups},
Ars Combinatoria, 100 (2011), 307--319.

\bibitem{KhosraviMahmoudi2010}
Khosravi, B. and Mahmoudi, M.,
\textit{On Cayley graphs of rectangular groups},
Discrete Mathematics, 310 (2010), no. 4, 804--811.



\bibitem{Wang2017}
Wang, S.,
\textit{When is the Cayley graph of a semigroup isomorphic to the Cayley graph of a group?},
Mathematica Slovaca, 67 (2017), no. 1, 33--40.

\bibitem{AlimirzaeiWitteMorris2025}
Alimirzaei, S. and Witte Morris, D.,
\textit{Colour-permuting automorphisms of complete Cayley graphs},
The Art of Discrete and Applied Mathematics, 8 (2025), no. 1, \#P1.04.

\bibitem{Khosravi2014}
Khosravi, B., Khosravi, B. and Khosravi, B.,
\textit{On color-automorphism vertex transitivity of semigroups},
European Journal of Combinatorics, 40 (2014), 55--64.

\bibitem{Khosravi2017}
Khosravi, B.,
\textit{The endomorphism monoids and automorphism groups of Cayley graphs of semigroups},
Semigroup Forum, 95 (2017), no. 1, 179--191.


\bibitem{LiShaoZeng2026}
Li, L., Shao, Y. and Zeng, L.,
\textit{The Isomorphism Problem for Cayley Graphs on Monogenic Semigroups},
arXiv preprint arXiv:2611.13417, 2026.

\bibitem{Howie1995}
Howie, J. M., 
\textit{Fundamentals of Semigroup Theory}, 
London Mathematical Society Monographs. New Series, Vol. 12, 
The Clarendon Press, Oxford University Press, New York, 1995.


\bibitem{DummitFoote2004}
Dummit, D. S. and Foote, R. M.,
\textit{Abstract Algebra},
3rd ed.,
John Wiley \& Sons, Hoboken, NJ, 2004.
\end{thebibliography}
\end{document}